\documentclass[11pt,a4paper]{article}
\usepackage[pdftex]{graphicx}
\usepackage{amsmath,amssymb,amsfonts,amsthm}
\numberwithin{equation}{section}
\usepackage{indentfirst}
\usepackage{enumitem} 
\usepackage[margin=1.3in]{geometry}
\usepackage{fancyhdr}
\usepackage{booktabs}   
\usepackage{array}      
\usepackage{float}     
\usepackage[colorlinks=true,linkcolor=magenta,citecolor=blue,urlcolor=cyan]{hyperref}
\usepackage{titlesec}
\usepackage{etoolbox}
\usepackage{graphicx}  
\usepackage{changepage}
\theoremstyle{plain}
\newtheorem{theorem}{Theorem}[section]
\newtheorem{lemma}[theorem]{Lemma}
\newtheorem{corollary}[theorem]{Corollary}

\newtheorem{remark}{Remark}[section]

\usepackage{comment}

\makeatletter
\renewcommand{\maketitle}{
	\begin{center}
		{\Large\bfseries{\@title}\par}
		\vskip 1em
		{\normalsize
			\lineskip .5em
			\begin{tabular}[t]{c}
				\@author
			\end{tabular}\par}
		\vskip 1.5em
	\end{center}
}
\makeatother

\usepackage{color}
\usepackage{xcolor}
\usepackage[normalem]{ulem} 
\usepackage{soul}

\usepackage{graphicx} 
\usepackage{xstring}  

\usepackage{xstring}
\usepackage{graphicx} 

\usepackage{marvosym}

\begin{document}
	\begin{center}{\bf \large
			{Refining Simultaneously $s$-Regular and $t$-Distinct Overpartitions by Properties of Nonoverlined Parts\\[0.15cm] }  }\vspace{0.2cm}
	\end{center}
	
	\begin{center}
		\footnotemark[1]
		\bf Anjelin Mariya Johnson, \footnotemark[2]
		\bf S. N. Fathima  

	\end{center}
	
	\vspace{1 cm}
	\begin{center}
		\begin{minipage}{0.85\textwidth}  
			
			\noindent{\bf Abstract:} 
	Ordinary partitions and overpartitions have been extensively studied from both analytical and combinatorial perspectives. In this paper, we extend the investigations to the partition function $\overline{\mathrm{RD}}_{s,t}(n)$, which counts the overpartitions of $n$  in which no part is divisible by $s$ and the non-overlined copies of each part appear fewer than $t$ times. We give combinatorial proofs of several identities that connect $\overline{\mathrm{RD}}_{s,t}(n)$ with several restricted partition functions including $s$-regular overpartitions and overpartitions whose non-overlined parts are $t$-regular. Using elementary methods, we establish congruences for $\overline{\mathrm{RD}}_{s,t}(n)$ modulo $2$.
			\\
			\vspace{.125cm}
			
			\vspace{.05cm}
			
		\end{minipage}
	\end{center}
	\section{Introduction}
	
	Let $n$ be a non-negative integer. Throughout this paper, we assume that $a$ and $q$ are complex numbers with $|q|<1$ and adopt the following standard notations.
	\begin{align*}
		(a;q)_0:=1,\qquad(a;q)_n:=\prod_{j=0}^{n-1}(1-aq^j),\qquad \text{and}\qquad (a;q)_\infty=\prod_{n=0}^{\infty}(1-aq^n).
	\end{align*}
	
	 An integer partition of a non negative integer $n$ is a weakly decreasing finite sequence  $\lambda=(\lambda_1,\lambda_2,\lambda_3,\cdots,\lambda_k)$ of positive integers, such that $\sum_{i=1}^{k}\lambda_i=n$. Each summand $\lambda_i$ is called a part of the partition. The number of partitions of $n$ is denoted by $p(n)$, with convention that $p(0)=1$. The generating function for ${p}(n)$ is given by
	 \begin{align}\label{p(n)}
	 	\sum_{n=0}^{\infty}{p}(n)q^n=\frac{1}{f_1}.
	 \end{align}
	
Corteel and Lovejoy~\cite{Corteel} introduced the concept of overpartition function, denoted by $\overline{p}(n)$. An overpartition of a positive integer $n$ is a partition of $n$, where the first occurrence of each part-size may be overlined.  For example, the eight overpartitions of $3$ are
	\[
	3,\ \overline{3},\ 2+1,\ \overline{2}+1,\ 2+\overline{1},\
	\overline{2}+\overline{1},\ 1+1+1,\ \overline{1}+1+1 .
	\]
The generating function for $\overline{p}(n)$ is given by
	\begin{align*}
			\sum_{n=0}^{\infty}\overline{p}(n)q^n=\frac{(-q;q)_\infty}{(q;q)_\infty}=\frac{f_2}{f_1^2}\label{over},
	\end{align*}
	for notational convenience, $f_m:=(q^m;q^m)_\infty$.\\
Since then overpartitions have attracted considerable attention from both arithmetical and combinatorial perspective. For example,
Munagi et.al \cite{MunagiSellers} investigated $s$-regular overpartitions of $n$ which enumerates an overpartition of $n$ in which none of the parts are divisible by $s$. Let $A_s(n)$ denote the number of
	$s$-regular overpartitions of $n$. Its generating function is
	\begin{align*}
		\sum_{n\ge 0}A_s(n)\,q^n
		= \frac{(-q;q)_\infty}{(-q^s;q^s)_\infty}\cdot\frac{(q^s;q^s)_\infty}{(q;q)_\infty}
		= \frac{f_2 f_s^2}{f_1^2 f_{2s}}.
	\end{align*}
	Alanazi, Alenazi, Keith and Munagi~\cite{munagi1} explored a type of overpartition function, denoted by $\overline{R}^*_\ell(n)$, which counts the number of overpartitions of $n$ in which the non-overlined parts are $\ell$-regular and the overlined parts are unrestricted.
	The generating function of 	$\overline{R}^*_\ell(n)$ reads as follows
	\[
	\sum_{n\ge0}\overline{R}^*_\ell(n)q^n=\frac{f_2f_\ell}{f_1^2}. 
	\]
Let $b_\ell(n)$\cite{pennison} denote the number of $\ell$-regular
	partitions of $n$ and denote by $b'_\ell(n)$~\cite{sellersdis} the number of $\ell$-regular partitions of
	$n$ into distinct parts. The generating functions for $b_\ell(n)$ and $b'_\ell(n)$ are given by
	\[
	\sum_{n\ge0}b_\ell(n)q^n=\frac{f_\ell}{f_1},
	\qquad
	\sum_{n\ge0}b'_\ell(n)q^n=\frac{f_2f_\ell}{f_1f_{2\ell}},
	\]
	respectively.
	Expectedly, the number of $t$-regular partitions of
	$n$ is equal to the number of $t$-distinct partitions of $n$ (see, Glashiers Theorem, \cite{andrews}).\\ In \cite{Keith1}, Keith introduced a partition of positive integer $n$, simultaneously $s$ regular and $t$ distinct partition if none of the parts are divisible by $s$ and parts appear fewer than $t$ times. He denoted their number
	by $\mathrm{RD}_{s,t}(n)$, so that
	\[
	\sum_{n\ge0}\mathrm{RD}_{s,t}(n)q^n=\frac{f_sf_t}{f_1f_{st}} .
	\]
	Keith~\cite{Keithbij} later gave a bijection between partitions that are simultaneously
	$s$-regular and $t$-distinct and partitions that are simultaneously $t$-regular and
	$s$-distinct. For arithmetic properties of $\mathrm{RD}_{s,t}(n)$ we refer the reader to \cite{BuragohainSaikia,Nadji}.
	
	Motivated by these developments, we investigate the overpartition analogue of $\mathrm{RD}_{s,t}(n)$. Let
	$\overline{\mathrm{RD}}_{s,t}(n)$ denote the number of overpartitions of $n$ in which no part is divisible by $s$ and the non-overlined copies of each part appear fewer than $t$ times. So a part may occur $t$ times in total only if its first occurrence is overlined.
	The generating function for $\overline{RD}_{s,t}(n)$ is given by
	\begin{align}\label{gf}
		\sum_{n\ge 0}\overline{RD}_{s,t}(n)\,q^n
		=\frac{f_2\,f_s^2\,f_t}{f_1^2\,f_{2s}\,f_{st}}.
	\end{align}
	For example, $\overline{RD}_{3,3}(3)=5$, with the corresponding overpartitions being
	\[
	2+1,\quad \overline{2}+1,\quad 2+\overline{1},\quad \overline{2}+\overline{1},\quad \overline{1}+1+1.
	\]
	
Our main objective is to prove combinatorially several identities that connect
	$\overline{\mathrm{RD}}_{s,t}(n)$ with the partition functions above. We further obtain congruences  for $\overline{\mathrm{RD}}_{s,t}(n)$ modulo $2$ using elementary $q$-series techniques.
	
	The paper is organised as follows:
	In section 2 we collect all of the Necessary Tools in next sections. In section 3 we focus on combinatorial proofs of partition identities and in section 4 we specifically prove arithmetic properties of the function $\mathrm{RD}_{s,t}(n)$. 

\section{Necessary Tools}
We rely heavily on an alternative representation for the generating function of  $\overline{\mathrm{RD}}_{s,t}(n)$ which involves Ramanujan's theta function 
		\begin{align*}
			\varphi(q):=\sum_{k=-\infty}^{\infty}q^{k^2}=1+2\sum_{k=1}^{\infty}q^{k^2}.
	\end{align*}
		We first state a lemma which provides connection between $\varphi(q)$ and the generating function for $\overline{\mathrm{RD}}_{s,t}(n)$ and plays a vital role in proving our results.
\begin{lemma}\label{theta1}
\begin{align*}
		\varphi(-q)=\frac{f_1^2}{f_2}=1+2\sum_{k\ge 1}(-1)^k q^{k^2}.
\end{align*} 
\end{lemma}
\noindent Thanks to Lemma \ref{theta1}, the generating function of $\overline{\mathrm{RD}}_{s,t}(n)$ can also be written as
\begin{align}
		\sum_{n\ge 0}\overline{RD}_{s,t}(n)\,q^n
	=\frac{f_t}{f_{st}}.\frac{\varphi(-q^s)}{\varphi(-q)}.
\end{align}
We also require a few other classical results from the theory of $q$-series.
	\begin{lemma}[Euler's Pentagonal number theorem; see Hirschhorn {\cite[Eq.1.6.1]{power}}]\label{pentagonal}
	\begin{align*}
		f_1=\sum_{k=-\infty}^{\infty}(-1)^kq^\frac{k(3k+1)}{2}.
	\end{align*}
\end{lemma}
\begin{lemma}[Jacobi; see Hirschhorn {\cite[Eq.1.7.1]{power}}] \label{jacobi}
	\begin{align*}
		f_1^3 = \sum_{n=0}^{\infty} (-1)^n (2n+1) q^{n(n+1)/2}.
	\end{align*}
\end{lemma}
Lastly we need the following well known result which follows from binomial theorem.
\begin{lemma}
	For a prime $p$ and positive integrs $m$ and $k$,
	\begin{align*}
		f_m^{p^k} \equiv f_{mp}^{p^{k-1}} \pmod{p^k}.\label{binomial}
	\end{align*}
\end{lemma}

	\section{Combinatorial Identities}
	In this section we prove identities connecting $\overline{\mathrm{RD}}_{s,t}(n)$ with the restricted partition functions above.
	\begin{theorem}\label{first}
		For a partition $\lambda \in \mathcal{RD}_{s,t+1}(n)$, the set of partitions enumerated by $RD_{s,{t+1}}(n)$, let $d(\lambda)$ be the number of part sizes of $\lambda$ that appear fewer than $t$ times. Then
		\[
		\overline{RD}_{s,t}(n) = \sum_{\lambda \in \mathcal{RD}_{s,t+1}(n)} 2^{d(\lambda)}.
		\]
	\end{theorem}
	\begin{proof}
	Let $\lambda\in\mathcal{RD}_{s,t+1}(n)$. Clearly, each part size of $\lambda$
		appears at most $t$ times. We count the ways of placing overlines on $\lambda$ so that the resulting overpartition lies in $\overline{RD}_{s,t}(n)$. Let $j$ be a part size of $\lambda$ that
		appears $m$ times. We now have 2 options for $m$ i.e, $m=t$ and $m<t$.
		If $m=t$, the first copy of $j$ must be overlined, whereas if $m<t$, we may either overline one
		copy of $j$ or leave all copies non overlined.  The choices for different part sizes are independent, and exactly $d(\lambda)$ part sizes have two choices, therefore $\lambda$ gives $2^{d(\lambda)}$ overpartitions in $\overline{\mathcal{RD}}_{s,t}(n)$.
		
	Conversely, removing the overlines from any $\pi\in\overline{\mathcal{RD}}_{s,t}(n)$
	gives a partition in $\mathcal{RD}_{s,t+1}(n)$. Hence each element of
	$\overline{\mathcal{RD}}_{s,t}(n)$ arises from exactly one $\lambda$, and summing
	over $\lambda\in\mathcal{RD}_{s,t+1}(n)$ completes the proof of Theorem \ref{first}.
	\end{proof}
	\begin{theorem}\label{thm:simple1}
		Let $s,t$ be coprime, then $\overline{RD}_{s,t}(n)$ equals the number of overpartitions of $n$ in which no part is divisible by $s$ and no non-overlined part is divisible by $t$.
	\end{theorem}
	\begin{proof}
		Let $\mathcal{C}_{s,t}(n)$ denote the set of overpartitions of $n$ in which no part is divisible by $s$ and no non-overlined part is divisible by $t$. Now we let $\overline{\mathcal{RD}}_{s,t}(n)$ denote the set of overpartitions counted by $\overline{RD}_{s,t}(n)$.
		Throughout, the overlined parts are simply carried along unchanged while the non-overlined parts are modified.\\
		\textit{From $\mathcal{C}_{s,t}(n) \to \overline{\mathcal{RD}}_{s,t}(n)$:}\\
		We begin with an overpartition $\lambda$ $\in$ $\mathcal{C}_{s,t}(n)$. Whenever a non overlined partsize $a$ repeats $t$ times merge them into a single non-overlined part $ta$. We keep repeating this until no other non-overlined parts appears $t$ or more times. Since the number of parts decreases at every merging, the process must occur at the latest when only $t$ part remains. Since $s \nmid a$ and $\gcd(s,t) = 1$, merging never produces a part divisible by $s$. For example, for $(s,t)=(3,2)$
		\[
		(\overline{5}, 1^7) \to (\overline{5}, 2, 1^5) \to (\overline{5}, 2^2, 1^3) \to (\overline{5}, 2^3, 1) \to (\overline{5}, 4, 2, 1).
		\]
		\textit{Tracing our steps back to $\mathcal{C}_{s,t}(n)$:}
		Merging and splitting are inverse to each other, whenever a non-overlined part is divisible by $t$, say it equals $ta$, split it into $t$ non-overlined parts each equal to $a$. Repeating this procedure must eventually lead to a collection of  non-overlined part indivisible by $t$, since each split increases the number of parts, this must occur at the latest when all parts are indivisible by $t$. Splitting never produces a part divisible by $s$, because each new part divides the old one. For example, for $(s,t)=(3,2)$
		\[
		(\overline{5}, 4, 2, 1) \to (\overline{5}, 2^3, 1) \to (\overline{5}, 2^2, 1^3) \to (\overline{5}, 2, 1^5) \to (\overline{5}, 1^7).
		\]
		
		Clearly, the final result does not depend on the order in which the merges (or splits) are carried out.
		Thus merging followed by splitting, or splitting followed by merging, returns the overpartition we started with. This gives the desired bijection, and hence completes the proof of Theorem \ref{thm:simple1}.
	\end{proof}
	We illustrate with an example
	\begin{table}[H]
		\centering
		\label{tab:s3t2n4}
		\begin{tabular}{ccc}
			$\mathcal{C}_{3,2}(4)$ &  & $\overline{\mathcal{RD}}_{3,2}(4)$ \\
			\hline
			$(1, 1, 1, 1)$ & $(1,1,1,1) \to (2,1,1) \to (2,2) \to (4)$ & $(4)$ \\
			$(\overline{1}, 1, 1, 1)$ & $(\overline{1},1,1,1) \to (2,\overline{1},1)$ & $(2, \overline{1}, 1)$ \\
			$(\overline{2}, 1, 1)$ & $(\overline{2},1,1) \to (\overline{2},2)$ & $(\overline{2}, 2)$ \\
			$(\overline{2}, \overline{1}, 1)$ & no step & $(\overline{2}, \overline{1}, 1)$ \\
			$(\overline{4})$ & no step & $(\overline{4})$ 
		\end{tabular}
	\end{table}
	
\begin{theorem}\label{thm:Abar}
	For a non negative integer $n$ and positive integers $s,t\ge2$,
	\[
	A_s(n)=\sum_{m\ge0}b_s(m)\,\overline{\mathrm{RD}}_{s,t}(n-tm).
	\]

\end{theorem}

\begin{proof}
	Let $\pi\in{\mathcal{A}}_s(n)$, the set of overpartitions enumerated by $A_s(n)$. For each part size $j$, group the
	non-overlined copies of $j$ in $\pi$ into as many groups of $t$ copies as
	possible, leaving fewer than $t$ copies behind. Remove all the groups from $\pi$
	and call the remaining overpartition $\sigma$. The overlined parts of $\pi$ remain
	in $\sigma$. Let $\mu$ be the partition that has one part $j$ for each group of
	copies of $j$. Let $|\mu|=m$.
	
Since the group of copies of $j$ has weight $tj$, it is easy to verify that $|\sigma|=n-tm$. Also since no part of
	$\sigma$ is divisible by $s$, and each part of $\sigma$ has fewer than $t$
	non-overlined copies, we conclude $\sigma\in\overline{\mathcal{RD}}_{s,t}(n-tm)$. Let $\mathcal{B}_s(m)$ denote the set of $s$ regular partitions of $m$ then, we conclude every
	part of $\mu$ is a part of $\pi$, implies $\mu\in\mathcal{B}_s(m)$.
	
	Conversely, let $\sigma\in\overline{\mathcal{RD}}_{s,t}(n-tm)$ and
	$\mu\in\mathcal{B}_s(m)$. Add to $\sigma$ a group of $t$ non-overlined copies of
	$j$ for each part $j$ of $\mu$. The resulting partition is an $s$-regular overpartition of $n$.
	Each part of $\sigma$ has fewer than $t$ non-overlined copies, so arranging the
	result into groups again gives back exactly $\sigma$ and $\mu$. Arranging and
	adding groups are therefore inverse maps, and
	$\pi\mapsto(\sigma,\mu)$ is a bijection
	\[
	{\mathcal{A}}_s(n)\longrightarrow
	\bigsqcup_{m\ge0}\overline{\mathcal{RD}}_{s,t}(n-tm)\times\mathcal{B}_s(m).
	\]
This completes the proof of Theorem \ref{thm:Abar}.
\end{proof}

	\begin{theorem}\label{thm:keith}
		Let $s,t\ge2$. Then $\overline{\mathrm{RD}}_{s,t}(n)$ equals the number of
		overpartitions of $n$ whose overlined parts are not divisible by $s$ and whose
		non-overlined parts form a $t$-regular, $s$-distinct partition.
	\end{theorem}
	
	\begin{proof}
		Consider an overpartition $\pi$ as a pair $(\alpha,\beta)$, where $\alpha$ is the
		partition into distinct parts formed by the overlined parts of $\pi$ and $\beta$ is
		the partition formed by its non-overlined parts. Then
		$\pi\in\overline{\mathcal{RD}}_{s,t}(n)$ if and only if $\alpha$ has distinct parts not divisible by $s$,
		and $\beta$ is simultaneously $s$-regular and $t$-distinct.
		Keith~\cite{Keithbij} constructed, for all $s,t\ge2$ and $m\ge0$, a bijection
		\[
		\kappa:\mathcal{RD}_{s,t}(m)\longrightarrow\mathcal{RD}_{t,s}(m).
		\]
		Hence $(\alpha,\beta)\mapsto(\alpha,\kappa(\beta))$ is the required bijection. This completes the proof of Theorem \ref{thm:keith}
	\end{proof}
	\begin{theorem}\label{thm:Rstar}
		For a non negative integer $n$ and positive integers $s,t\ge2$,
		\[
		\overline{R}^*_t(n)=\sum_{k\ge0}\overline{R}^*_t(k)\,\overline{\mathrm{RD}}_{s,t}(n-sk).
		\]
	
	\end{theorem}
	
	\begin{proof}
		Let $\overline{\mathcal D}_t(n)$ be the set of overpartitions of $n$ in which each
		part has fewer than $t$ non-overlined copies. Applying Glaisher's bijection to the
		non-overlined parts and leaving the overlined parts unchanged gives
		$|\overline{\mathcal D}_t(n)|=\overline{R}^*_t(n)$.
		
		For $\pi\in\overline{\mathcal D}_t(n)$, we divide by $s$ the overpartition formed by
		the parts of $\pi$ that are multiples of $s$ and denote by $\pi_1$ and the remaining parts are denoted by $\pi_2$.
	 The overlined parts of $\pi_1$ and $\pi_2$  remains unaltered. Also the multiplicity of $\pi_1$ and $\pi_2$ doesnot change on dividing by s, therefore each part of $\pi_1$ still has fewer than $t$
		non-overlined copies. Hence, we have $|\pi_1|=k$, then $\pi_1\in\overline{\mathcal D}_t(k)$ and
		$\pi_2\in\overline{\mathcal{RD}}_{s,t}(n-sk)$.
		
		Conversely, given $\pi_1\in\overline{\mathcal D}_t(k)$ and
		$\pi_2\in\overline{\mathcal{RD}}_{s,t}(n-sk)$, we multiply every part of $\pi_1$ by $s$
		and combine the result with $\pi_2$. Parts coming from $\pi_1$ are divisible by $s$
		and parts of $\pi_2$ are not, thus no part size appears in both. The result lies in
		$\overline{\mathcal D}_t(n)$, and on splitting we get back $(\pi_1,\pi_2)$.
		Hence
		\[
		\overline{\mathcal D}_t(n)\longleftrightarrow
		\bigsqcup_{k\ge0}\overline{\mathcal D}_t(k)\times\overline{\mathcal{RD}}_{s,t}(n-sk),
		\]
		and taking sizes proves the theorem. This completes the proof of Theorem \ref{thm:Rstar}.
	\end{proof}
\begin{theorem}\label{thm:signed}
	For a non negative integer $n$ and positive integers $s,t\ge2$. For an overpartition $\pi$, let $\mathrm{ov}(\pi)$ and
	$\mathrm{nov}(\pi)$ denote the number of overlined parts and the number of
	non-overlined parts of $\pi$, respectively, and for a partition $\mu\in\mathcal{B}'_s(n/t)$(the set of $s$ regular partitions of $\frac{n}{t}$ into distinct parts), let
	$\ell(\mu)$ denote the number of parts of $\mu$. Then
	\begin{align*}
		\sum_{\pi\in\overline{\mathcal{RD}}_{s,t}(n)}(-1)^{\mathrm{ov}(\pi)}
		&=\sum_{\mu\in\mathcal{B}'_s(n/t)}(-1)^{\ell(\mu)},\\
		\sum_{\pi\in\overline{\mathcal{RD}}_{s,t}(n)}(-1)^{\mathrm{nov}(\pi)}
		&=\sum_{\mu\in\mathcal{B}'_s(n/t)}(-1)^{(t-1)\ell(\mu)},
	\end{align*}
	where $\mathcal{B}'_s(n/t)=\emptyset$ if $t\nmid n$.
\end{theorem}
\begin{proof}
	We have for $\pi\in\overline{\mathcal{RD}}_{s,t}(n)$, no part size of $\pi$ occurs more than
	$t$ times, and part size that occurs exactly $t$ times has its first occurrence
	overlined. Suppose that some part size of $\pi$ occurs fewer than $t$ times, and
	let $j$ be the smallest such part size, we define $\omega(\pi)$ as follows: if the
	first occurrence of $j$ in $\pi$ is overlined we remove the overline otherwise we
	overline it. Since $j$ occurs at most $t-1$ times, $\omega(\pi)$ has at most $t-1$
	non-overlined copies of $j$, therefore $\omega(\pi)\in\overline{\mathcal{RD}}_{s,t}(n)$.
	Since the multiplicity does not get altered, $j$ remains the smallest part size of
	$\omega(\pi)$ that occurs fewer than $t$ times. Hence $\omega(\omega(\pi))=\pi$.
	The map $\omega$ changes each of $\mathrm{ov}$ and $\mathrm{nov}$ by exactly $1$,
	hence, the terms extracted from $\pi$ and $\omega(\pi)$
	cancel out.
	
	What remains are the $\pi$ in which every part size occurs exactly $t$ times.
	Now replacing each block of $t$ equal parts of $\pi$ with a single part gives a
	bijection onto $\mathcal{B}'_s(n/t)$. Further if $\pi$ corresponds to $\mu$, then
	$\mathrm{ov}(\pi)=\ell(\mu)$ and $\mathrm{nov}(\pi)=(t-1)\ell(\mu)$. This completes the proof of Theorem \ref{thm:signed}.
\end{proof}

\begin{remark}
	The theorem \ref{thm:signed} can be proved alternatively with generating function arguments. If $x$ and $y$ marks the overlined and non overlined parts respectively, then
	\[
	\sum_{\pi\in\overline{\mathcal{RD}}_{s,t}}x^{\mathrm{ov}(\pi)}y^{\mathrm{nov}(\pi)}q^{|\pi|}
	=\prod_{\substack{k\ge1\\ s\nmid k}}(1+xq^k)\,\frac{1-y^tq^{tk}}{1-yq^k},
	\]
On setting $(x,y)=(-1,1)$ and $(x,y)=(1,-1)$ we have
	\[
	\prod_{\substack{k\ge1\\ s\nmid k}}\bigl(1-q^{tk}\bigr)
	\qquad\text{and}\qquad
	\prod_{\substack{k\ge1\\ s\nmid k}}\bigl(1+(-1)^{t-1}q^{tk}\bigr),
	\]
This completes the proof of Theorem \ref{thm:signed}.
\end{remark}
	\begin{corollary}\label{cor:signed}
		For a non negative integer $n$ and positive integers $s,t\ge2$
		\begin{enumerate}
			\item[\textup{(i)}] If $t\nmid n$, then exactly half of the overpartitions in
			$\overline{\mathcal{RD}}_{s,t}(n)$ have an even number of overlined parts.
			\item[\textup{(ii)}] If $t$ is odd, then
			$\sum_{\pi\in\overline{\mathcal{RD}}_{s,t}(n)}(-1)^{\mathrm{nov}(\pi)}=b'_s(n/t)$.
			\item[\textup{(iii)}] If $n<st$, then
			\[
			\sum_{\pi\in\overline{\mathcal{RD}}_{s,t}(n)}(-1)^{\mathrm{ov}(\pi)}=
			\begin{cases}
				(-1)^k, & \text{if } n=tk(3k\pm1)/2 \text{ for some integer } k\ge0,\\
				0, & \text{otherwise.}
			\end{cases}
			\]
		\end{enumerate}
	\end{corollary}
	
	\begin{proof}
		\textup{(i)} If $t\nmid n$, then $\mathcal{B}'_s(n/t)=\emptyset$, so by
		Theorem~\ref{thm:signed} the number of $\pi\in\overline{\mathcal{RD}}_{s,t}(n)$ with
		$\mathrm{ov}(\pi)$ even equals the number with $\mathrm{ov}(\pi)$ odd.
		
		\textup{(ii)} If $t$ is odd, then $(t-1)\ell(\mu)$ is even, so every term on the
		right-hand side of the second identity in Theorem~\ref{thm:signed} equals $1$, and
		the sum is $b'_s(n/t)$.
		
		\textup{(iii)} Let $m=n/t$. If $m<s$, no part of a partition of $m$ is divisible
		by $s$, so $\mathcal{B}'_s(m)$ is the set of all partitions of $m$ into distinct
		parts. using Lemma \ref{pentagonal} in Theorem \ref{thm:signed} we have
		\[
		\sum_{\mu\in\mathcal{B}'_s(m)}(-1)^{\ell(\mu)}=
		\begin{cases}
			(-1)^k, & \text{if } m=k(3k\pm1)/2,\\
			0, & \text{otherwise}.
		\end{cases}
		\]
		 If $t\nmid n$, both sides are $0$ by \textup{(i)}. Hence the corollary \ref{cor:signed} follows.
	\end{proof}
	\begin{theorem}\label{thm:scale}
		Let $s,t\ge2$. Then $\overline{\mathrm{RD}}_{s,t}(n)$ equals the number of
		partitions of $sn$ in which
		\begin{enumerate}
			\item[\textup{(i)}] each part not divisible by $s$ appears either $0$ or $s$ times,
			\item[\textup{(ii)}] no part is divisible by $s^2$, and
			\item[\textup{(iii)}] each part divisible by $s$ appears at most $t-1$ times.
		\end{enumerate}
	\end{theorem}
	
	\begin{proof}
		Let $\mathcal{E}_{s,t}(sn)$ be the set of partitions of $sn$ satisfying
		\textup{(i)}--\textup{(iii)}. Given $\pi\in\overline{\mathcal{RD}}_{s,t}(n)$, replace
		each overlined part $\overline{j}$ by $s$ copies of $j$, and each non-overlined
		part $k$ by the single part $sk$. The weight is then multiplied by $s$. Since no part of
		$\pi$ is divisible by $s$, the parts of the image that are not divisible by $s$
		come from the overlined parts of $\pi$. These are distinct, so each such part
		appears exactly $s$ times. The remaining parts have the form $sk$ with $s\nmid k$,
		so none of them is divisible by $s^2$, and each appears at most $t-1$ times because
		$k$ has fewer than $t$ non-overlined copies in $\pi$. Hence the image lies in
		$\mathcal{E}_{s,t}(sn)$.
		
		Conversely, let $\lambda\in\mathcal{E}_{s,t}(sn)$. Also from \textup{(i)}, each part $j$ of
		$\lambda$ with $s\nmid j$ occurs in a single block of $s$ copies. We now replace this
		block by $\overline{j}$. By \textup{(ii)}, every other part has the form $sk$ with
		$s\nmid k$ and we replace it by $k$. Lastly from \textup{(iii)}, each $k$ has fewer than $t$
		non-overlined copies, therfore the result lies in $\overline{\mathcal{RD}}_{s,t}(n)$. The
		two maps are inverse to each other, this completes the proof of Theorem \ref{thm:scale}.
	\end{proof}
\begin{theorem}\label{thm:bounds}
For $n\ge 1$ and $s,t\ge 2$. Then
	\[
	2\,b'_s(n)\;\le\;\overline{\mathrm{RD}}_{s,t}(n)\;\le\;\overline{p}(n).
	\]
\end{theorem}

\begin{proof}
	Consider the power series $A=\sum a_nq^n$ and $B=\sum b_nq^n$ we write $A\ge B$ if
	$a_n\ge b_n$ for all $n$. From 
	(\ref{gf}),
	\[
	\sum_{n\ge0}\overline{\mathrm{RD}}_{s,t}(n)q^n
	=\prod_{\substack{k\ge1\\ s\nmid k}}(1+q^k)\bigl(1+q^k+\dots+q^{(t-1)k}\bigr).
	\]
	For the lower bound, note that since $t\ge2$, each factor satisfies
	\[
	(1+q^k)\bigl(1+q^k+\dots+q^{(t-1)k}\bigr)\ge(1+q^k)^2\ge 1+2q^k .
	\]
	Hence
	\[
	\sum_{n\ge0}\overline{\mathrm{RD}}_{s,t}(n)q^n\ge\prod_{\substack{k\ge1\\ s\nmid k}}(1+2q^k)
	=\sum_{n\ge0}\Bigl(\sum_{\mu\in\mathcal{B}'_s(n)}2^{\ell(\mu)}\Bigr)q^n .
	\]
	For $n\ge1$ we have, for every $\mu\in\mathcal{B}'_s(n)$, $\ell(\mu)\ge1$, therefore the coefficient
	of $q^n$ on the right side of above identity is at least $2\,b'_s(n)$.\\
	Similarly, for the upper bound, we note that for every $k\ge1$,
	\[
	1+q^k+\dots+q^{(t-1)k}\le\frac{1}{1-q^k}
	\qquad\text{and}\qquad
	1\le\frac{1+q^k}{1-q^k}.
	\]
	We apply the first inequality to the factors with $s\nmid k$, and use the second inequality
	to include a factor $(1+q^k)/(1-q^k)$ for each $k$ with $s\mid k$. This gives
	\[
	\sum_{n\ge0}\overline{\mathrm{RD}}_{s,t}(n)q^n
	\le\prod_{k\ge1}\frac{1+q^k}{1-q^k}=\sum_{n\ge0}\overline{p}(n)q^n .
	\]
	This completes the proof of Theorem \ref{thm:bounds}.
\end{proof}
	\section{Arithmetic properties}
	We now provide the parity of $\overline{RD}_{s,t}(n)$ for certain arithmetic progressions.
	\begin{theorem}\label{thm:parity}
		For a non negative integer $n$ and positive integers $s,t\ge2$
		\begin{enumerate}
			\item[(i)] $\overline{RD}_{s,t}(tn+r)\equiv 0 \pmod{2}$ for every $1\le r\le t-1$,
			\item[(ii)] $\overline{RD}_{s,t}(tn)\equiv b'_s(n) \pmod{2}$,
				\item[(iii)] Let $p\ge5$ be a prime and $a\ge1$ an integer such that $p^a\mid s$. If $r$ is an
			integer for which $24r+1$ is not congruent to a square modulo $p^a$, then for all $n\ge0$,
			\[
			\overline{\mathrm{RD}}_{s,t}\bigl(tp^an+tr\bigr)\equiv0\pmod{2}.
			\]
		\end{enumerate}
	\end{theorem}
	
	\begin{proof}
	Since from Lemma \ref{theta1} we have 
		\[
		\varphi(-q)\equiv\varphi(-q^s)\equiv 1 \pmod{2},
		\]
the generating function for $\overline{RD}_{s,t}(n)$ can be written as
		\[
		\sum_{n\ge 0} RD_{s,t}(n)\,q^n
		= \frac{\varphi(-q^s)}{\varphi(-q)}\cdot\frac{f_t}{f_{st}}
		\equiv \frac{f_t}{f_{st}} \pmod{2}.
		\]
		On extracting the terms of the form $q^{tn+r}$, for  $1\le r\le t-1$, (i) of Theorem \ref{thm:parity} follows.\\
		Similarly extracting the terms of the form $q^{tn}$ and then replacing $q^t$ by $q$, we obtain
	\begin{align}\label{imp}
		\sum_{n\ge 0} RD_{s,t}(tn)\,q^n \equiv \frac{f_1}{f_s} \pmod{2}.
	\end{align}
		Since $(q^k;q^k)_\infty \equiv (-q^k;q^k)_\infty \pmod 2$ for every $k\ge1$, we have
		\[
		\frac{f_1}{f_s}\equiv \frac{(-q;q)_\infty}{(-q^s;q^s)_\infty}
		= \sum_{n\ge 0} b'_s(n)\,q^n \pmod{2},
		\]
		 which proves (ii). 
		 	Using Lemma \ref{pentagonal} in the above congruence we obtain
		 \begin{equation}\label{eq:pent}
		 	\sum_{n\ge0}\overline{\mathrm{RD}}_{s,t}(tn)q^n\equiv
		 	\frac{1}{f_s}\sum_{k=-\infty}^{\infty}(-1)^kq^{k(3k+1)/2}\pmod{2}.
		 \end{equation}
		 Now we are interested in comparing the coefficients of $q^{p^an+r}$ and $q^{k(3k+1)/2}$,
		 that is, whether
		 \[
		 r\equiv\frac{k(3k+1)}{2}\pmod{p^a}
		 \]
		 for some integer $k$. If this were possible, then completing the square would give
		 \[
		 24r+1\equiv(6k+1)^2\pmod{p^a}.
		 \]
		 This is impossible, since $24r+1$ is not congruent to a square modulo $p^a$. Thus the
		 right-hand side of \eqref{eq:pent} contains no terms of the form $q^{p^an+r}$. Comparing the
		 coefficients of $q^{p^an+r}$ on both sides of \eqref{eq:pent} completes the proof of Theorem \ref{thm:parity}
	\end{proof}
	\begin{corollary}\label{cor:parity}For $n\geq1$, we have
		\begin{enumerate}[label=\textup{(\roman*)}]
			\item $\overline{\mathrm{RD}}_{2,t}(tn)\equiv p(n)\pmod 2$.
			\item $\overline{\mathrm{RD}}_{3,t}(tn)$ has the same parity as the number of partitions of $n$ into parts congruent to $\pm 1$ modulo $6$.
		\end{enumerate}
	\end{corollary}
	
	\begin{proof}
\textup{(i)} Setting $s=2$ in (\ref{imp}) and using (\ref{p(n)}), we have
		\[
		\sum_{n\ge 0}\overline{\mathrm{RD}}_{2,t}(tn)\,q^n
		\equiv \frac{f_1}{f_2} \equiv \frac{f_1}{f_1^{2}} = \frac{1}{f_1}
		= \sum_{n\ge 0} p(n)\,q^n \pmod 2 .
		\]
		
		\textup{(ii)} The generating function for partitions into parts
		congruent to $\pm 1$ modulo $6$ is
		\[
		\prod_{k\ge 1}\frac{1}{(1-q^{6k-1})(1-q^{6k-5})}
		= \frac{f_2 f_3}{f_1 f_6},
		\]
		since removing from $1/f_1$ the parts divisible by $2$ or by $3$ gives
		$\dfrac{1}{f_1}\cdot\dfrac{f_2 f_3}{f_6}$. Reducing Modulo $2$ we obtain
		\[
		\frac{f_2 f_3}{f_1 f_6} \equiv \frac{f_1^{2} f_3}{f_1 f_3^{2}}
		= \frac{f_1}{f_3}
		\equiv \sum_{n\ge 0}\overline{\mathrm{RD}}_{3,t}(tn)\,q^n \pmod 2
		\]
		by (\ref{imp}) with $s=3$. Comparing coefficients of $q^n$ proves \textup{(ii)}.
		This completes the proof of Theorem \ref{cor:parity}.
	\end{proof}
	
	\noindent\textsuperscript{1,2}Ramanujan School of Mathematical Sciences,\\Department of Mathematics,\\ Pondicherry University,\\ Puducherry - 605014, India. \\
	
	\noindent Email: \texttt{anjelinvallialil@pondiuni.ac.in} \\
	Email: \texttt{dr.fathima.sn@pondiuni.ac.in}  (\Letter)

\begin{thebibliography}{99}
		
		\bibitem{munagi1} Alanazi, A., Alenazi, B., Keith, W., and Munagi, A, Refining overpartitions by properties of non-overlined parts, \textit{Contributions to Discrete Mathematics}, \textbf{17}(2), 96-111 (2022).
		\bibitem{andrews} 
		Andrews, G. E., Eriksson, K, Integer partitions, \textit{Cambridge university press} (2004).
		\bibitem{BuragohainSaikia} Buragohain, P., and Saikia, N, Some new congruences for simultaneously s-regular and t-distinct partition function. Russian Mathematics, \textbf{68}(10), 14-17.
		
		\bibitem{Corteel} Corteel, S., and Lovejoy, J, Overpartitions, \textit{Transactions of the American Mathematical Society}, 1623-1635 (2004).
		
		\bibitem{power} Hirschhorn, M. D, The power of q: a personal journey, \textit{Springer} (2017).
		
		\bibitem{Keith1} Keith, W. J, Partitions into parts simultaneously regular, distinct, and/or flat, \textit{Combinatorial and Additive Number Theory}, (157-170), (2015).
		
		\bibitem{Keithbij} Keith, W. J, A bijection for partitions simultaneously $ s $-regular and $ t $-distinct, arXiv preprint arXiv:2207.13840 (2022).
		\bibitem{pennison}
		Lovejoy, J., and Penniston, D, 3-regular partitions and a modular K3 surface, \textit{Contemporary Mathematics}, \textbf{291}, 177-182 (2001).
		
		\bibitem{MunagiSellers} Munagi, A. O, and Sellers, J. A, Refining overlined parts in overpartitions via residue classes: bijections, generating functions, and congruences, \textit{Util. Math}, \textbf{95}, 33-49 (2014).
		
		\bibitem{Nadji}
		Nadji, M. L., Ahmia, M, Partitions into parts simultaneously regular and distinct, {\it Journal of the Ramanujan Mathematical Society}, \textbf{40}(2), (2025).
		\bibitem{sellersdis}
		Sellers, J. A,  Parity results for p-regular partitions with distinct parts, \textit{Ars Combinatoria}, \textbf{69}, 143-146 (2003).

	
	\end{thebibliography}
\end{document}